\documentclass[a4paper,12pt,reqno]{article}

\usepackage{hyperref}

\usepackage{pgf,tikz}
\usetikzlibrary[patterns]
\usepackage{mathrsfs}
\usetikzlibrary{arrows}
\usepackage{xcolor}

\usepackage{fancyhdr}
\usepackage{stmaryrd}
\usepackage[scale=0.75]{geometry}
\usepackage{mathtools}
\usepackage{color}
\usepackage{url}
\usepackage{amsmath}
\usepackage{amsthm}
\usepackage{amssymb}
\usepackage{amscd}          			

\usepackage{bbm}            			
\usepackage{mathrsfs}           		

\usepackage[T1]{fontenc}       		
\usepackage[english]{babel}     		

\usepackage{graphicx}          		

\usepackage{verbatim}           		

\usepackage{esint}

\theoremstyle{plain}
\newtheorem{Theorem}{Theorem}[section]
\newtheorem{Lemma}[Theorem]{Lemma}
\newtheorem{Corollary}[Theorem]{Corollary}
\newtheorem{Proposition}[Theorem]{Proposition}
\newtheorem{Conjecture}[Theorem]{Conjecture}
\newtheorem{theorem}[Theorem]{Theorem}

\theoremstyle{definition}
\newtheorem{Definition}[Theorem]{Definition}

\theoremstyle{remark}
\newtheorem{Remark}[Theorem]{Remark}
\newtheorem{Question}[Theorem]{Question}

\newtheorem{Claim}{Claim}

\newtheorem{example}[Theorem]{Example}

\newcommand{\N}{\mathbb{N}}     
\newcommand{\R}{{\mathbb{R}}}     

\newcommand{\Rn}{\R^n}

\newcommand{\calR}{\mathscr{R}}

\DeclareMathOperator{\loc}{loc}			

\usepackage[mathcal]{eucal}					

\newcommand{\todo}[1]{\vspace{5 mm}\par \noindent
\marginpar{\textsc{}} \framebox{\begin{minipage}[c]{0.95
\textwidth} \tt #1
\end{minipage}}\vspace{5 mm}\par}

\newcommand{\Rd}{\color{red}}

\newcommand{\ra}{\rangle}

\renewcommand{\geq}{\geqslant}
\renewcommand{\leq}{\leqslant}
\renewcommand{\epsilon}{\varepsilon}

\newcommand{\liminfe}{\mathop{\underline{\lim}}}

\newcommand{\cO}{{\mathcal O}}
\newcommand{\cA}{{\mathcal A}}
\newcommand{\cB}{{\mathcal B}}
\newcommand{\Rtwo}{{\R^2}}

\newcommand{\Lone}{{L^1}}
\newcommand{\Lp}{{L^p}}
\newcommand{\Loneloc}{{L^1_{\loc}}}
\newcommand{\Lploc}{{L^p_{\loc}}}

\newcommand{\Mphi}{{M_\varphi}}
\newcommand{\Malpha}{{M_\alpha}}
\newcommand{\Mlog}{{M_{\log}}}
\newcommand{\Ms}{{M_{\mbox{\scriptsize st}}}}
\newcommand{\MHL}{{M_{\mbox{\scriptsize HL}}}}
\newcommand{\Mlogz}{{{M_{\log,0}}}}
\newcommand{\Mlogo}{{{M_{\log,1}}}}
\newcommand{\Mlogt}{{{M_{\log,2}}}}

\newcommand{\Mlogn}{{{M_{\log,n}}}}

\newcommand{\BMO}{{\rm BMO}}
\newcommand{\BMOphi}{{\BMO_{\varphi}}}
\newcommand{\BMOalpha}{{\BMO_{\alpha}}}
\newcommand{\BMOlog}{{\BMO_{\log}}}
\newcommand{\BMOs}{{\BMO_{\mbox{\scriptsize st}}}}
\newcommand{\BMOphip}{{\BMO_{\varphi,p}}}

\newcommand{\BMOsp}{{\BMO_{{\mbox{\scriptsize st}},p}}}
\newcommand{\BLO}{{\rm BLO}}

\newcommand{\Ibar}{{\overline{I}}}

\title{\textbf{On some moderated strong maximal functions\\ and BMO spaces}}

\usepackage{MnSymbol}

\author{Galia Dafni and Laurent Moonens}

\begin{document}

\maketitle

\begin{quote}
    This work is dedicated to the memory of Joseph M. Rosenblatt.
\end{quote}
\section{Introduction}
Maximal functions, which measure how big the averages of a function can get, are fundamental objects in analysis, and control the behavior of many other operators.  The question of their boundedness on certain function spaces has been an object of study for many decades.  The classical Hardy-Littlewood maximal function in $\R^n$ involves averages over cubes or balls.  When replacing these by averages over rectangles in $\R^2$, or the analogous objects in higher dimensions, the behavior of the maximal function is fundamentally altered. 

Restricting to rectangles which have sides parallel to the axes gives us the so-called {\em strong maximal function} $\Ms$.  The product structure then means that it inherits the boundedness of the Hardy-Littlewood maximal function on $L^p$, $1 < p < \infty$, but  for $p = 1$ the weak-type $(1,1)$ boundedness no longer holds and is replaced by weak-type boundedness on $L\log L(\R^2)$.

When restricting further to 
 a \emph{fixed subcollection} of such rectangles (often assumed to be invariant under translations or homothecies or to be a \emph{differentiation basis}) intermediate between that of all squares, and that of all rectangles with sides parallel to the axes, one gets a range of maximal operators representing transitions between the Hardy-Littlewood and strong maximal operators. Remarkably, in the setting of translation-invariant bases, A.~Stokolos \cite{Stokolos88} proved a dichotomy on the possible behavior of these maximal operators: either they enjoy a weak type $(1,1)$ inequality as does the Hardy-Littlewood maximal operator, or they enjoy a \emph{sharp} weak-type inequality in $L\log L(\R^2)$ in the same fashion as the strong maximal operator.

In this paper, we are interested in studying a family of maximal operators allowing us to transition between cubes and rectangles in another natural way, and which, to our knowledge, has not been explored much until now. The relevant quantity to consider is the eccentricity $\sigma(R)$ of a rectangle $R$, which we take to be the ratio of its longest to shortest sides.  {\em Moderating} (or {\em mollifying}) the strong maximal operator by dividing by $\varphi(\sigma(R))$, where $\varphi$ is a nondecreasing function from $[1,\infty)$ to itself, gives the maximal operator $\Mphi$.  This definition was inspired by the case $\varphi(t) = t^\alpha$, $\alpha > 0$,  introduced (for a different purpose) by Durcik, Slavíková and Thiele \cite{DST}, who proved weak-type $(1,1)$ boundedness for the corresponding operator $\Malpha$.

Taking this as our starting point, we ask how the boundedness properties of $\Mphi$ depend on $\varphi$.  Since the case of $L^p$, $1 < p < \infty$, is inherited from $\Ms$, this question is only interesting when looking at the endpoint cases.  In particular, for $p = 1$, we extend the result of \cite{DST} to the following one (a proof of which will be given at the end of Section~\ref{sec.weak-beh}).

\begin{theorem}\label{thm.main-1}
If
\begin{equation}
\label{eqn:integrable}
\int_1^\infty \frac{1}{\varphi(x)}\frac{dx}{x} < \infty,
\end{equation}
then the maximal operator $M_\varphi$ is of weak-type $(1,1)$.  Conversely, weak-type $(1,1)$ boundedness fails when condition \eqref{eqn:integrable} fails, provided $\varphi(x^2\varphi(x)) = \cO(\varphi(x))$ as $x \to \infty$.
\end{theorem}
A particular distinguished case of the converse assertion is that of $\Mlog$, obtained by taking $\varphi(t) = 1 + \log t$, and for this maximal operator we show that weak-type $(\Phi, \Phi)$ boundedness fails for a class of Orlicz functions $\Phi$ (Proposition ~\ref{prop.mlog-not-wpp}).

Turning to the endpoint $p = \infty$, while all maximal operators considered here are trivially bounded on $L^\infty$, we are interested in extending this boundedness to spaces of functions of bounded mean oscillation (BMO).  Our starting point is the work of Bennett, Devore and Sharpley \cite{BDS}, which implies that the Hardy-Littlewood maximal function $\MHL f$ of a function $f \in \BMO(\Rn)$, if not identically infinite, is also in $\BMO(\Rn)$.  A refinement of this result by Bennett \cite{Bennett} shows that such maximal functions are in fact in $\BLO(\Rn)$, the space of functions of bounded lower oscillation.

While classically $\BMO(\Rn)$ is defined by bounding the mean oscillation of locally integrable functions over cubes or balls, just as in the case of the Hardy-Littlewood maximal function, one can replace these by elements of another basis \cite{Shapes}. When this basis consists of rectangles with sides parallel to the axes, we again use the terminology {\em strong} to refer to the corresponding BMO space, denoted $\BMOs$ (an alternative terminology is {\em little} BMO).  In view of our construction of the moderated maximal functions, two questions immediately arise: can we define the corresponding moderated BMO spaces $\BMOphi(\Rn)$, and what are the boundedness properties of the maximal functions when acting on those spaces? 

Surprisingly, the dependence of the answers to these questions on the choice of the moderating function differs significantly from the results described above.  First, while the moderated maximal functions $\Mphi$ are not pointwise comparable to $\MHL$ for $\varphi(t) = o(t)$ (Proposition~\ref{prop.pointwise}),  the identification of $\BMOphi(\R^2)$ with $\BMO(\R^2)$ occurs not just for $\varphi(t) = t$ but for a wide range of $\varphi$, including $\varphi(t) = 1 + \log t$:
\begin{theorem}\label{thm.main-2}
\label{thm.BMOphi}
If $\varphi$ is a moderating function then $\BMOphi(\R^2) = \BMO(\R^2)$ as sets,  with comparable norms, if and only if $\frac{\log t}{\varphi(t)}$ is bounded on $[1,\infty)$.
\end{theorem}

The latter theorem is proved at the end of Section~\ref{sec:moderatedBMO}, with the negative result following from Example~\ref{ex:Korenovskii}, set in the square $[0,1]^2$, where we provide a range of moderated strong $\BMO$ spaces which do not coincide with $\BMO$ nor with $\BMOs$. The example by Korenovskii \cite[Example~2.32]{Kor}, showing that $\BMO\supsetneq \BMOs$, can be viewed as a special case of ours.

In particular, we show in Example~\ref{ex:Korenovskii} that if $\frac{\log \log t}{\varphi(t)} \to 0$ as $t \to \infty$, we have that 
$\BMOphi([0,1]^2) \supsetneq \BMOs([0,1]^2)$.

Moreover, in contrast with the case of $\BMOlog$ (obtained by taking $\varphi(t) = 1 + \log t$) which is identified with $\BMO$ as mentioned above, when $\varphi(t) = 1 + \log t\log t$ for $t \ge e$ we have
$$\BMOs([0,1]^2) \subsetneq \BMOphi([0,1]^2) \subsetneq \BMO([0,1]^2).$$
\\

Turning now to the action of moderated maximal operators on moderated BMO spaces, we also have a significant difference from the case $p = 1$.  While $\Mlog$ did not have the same boundedness properties as $\MHL$ at that endpoint, we have the following extension of the results of Bennett, Devore and Sharpley \cite{BDS} and Bennett \cite{Bennett}:
\begin{theorem}\label{thm.main-3}
\label{thm.MlogBMO}
Consider a function $f \in \BMO(\R^2)$ and a moderating function $\varphi$ satisfying $\varphi(t) \gtrsim 1 + \log t$.   If $\Mphi f$ is not identically infinite then
$$\|\Mphi f\|_\BLO \le C\|f\|_\BMO.$$
\end{theorem}
This result, which is restated and proved at the beginning of Section~\ref{sec:unboundedness}, should be contrasted with the result of Shaabani \cite{SHAABANI} showing that the strong maximal function is not bounded on BMO.  In conclusion, taking account of the behavior at $p = 1$ and on BMO, we see that $\Mlog$ lies strictly between $\MHL$ and $\Ms$.

On the other hand, we show the unboundedness of some moderated strong maximal functions on $\BMO_\varphi$ by extending the aforementioned result of Shaabani \cite{SHAABANI}, the moderated context requiring a substantial modification of some of the proofs -- see Section~\ref{sec:unboundedness}.
\begin{theorem}\label{thm.main-4}
Consider a sublinear 
concave moderating function $\varphi$ satisfying $\varphi(t) \gtrsim 1 + \sqrt{\log t}$ for $t\geq 1$. If $\psi$ is a moderating function satisfying $\psi(t)=o(\log \log t)$ when $t\to\infty$, then $M_\psi$ is \emph{not} bounded from $\BMO_\varphi(\R^2)$ to $\BMO(\R^2)$.
\end{theorem}

\section{Moderated strong maximal operators}

In what follows, we work in the Euclidean plane $\R^2$ and call a \emph{rectangle} any set of the form:
$$ 
R=[a,b]\times [c,d],
$$
with real numbers $a<b$ and $c<d$ (this is sometimes called a \emph{$2$-interval} to distinguish it from rectangles with arbitrary orientations, which are not considered here). Denoting the sidelengths by $\ell_1(R) = b-a, \ell_2(R) = d-c$, we shall also define $L(R):=\max_{i = 1,2} \ell_i(R)$ and $\ell(R):=\min_{i = 1,2} \ell_i(R)$; finally we define the \emph{eccentricity} $\sigma(R)\in [1,\infty)$ by:
$$
\sigma(R):=\frac{L(R)}{\ell(R)}.
$$
We denote by $\calR$ the collection of all rectangles in $\R^2$ parallel to the axes.  A {\em square} is just an $R \in \calR$ with $\sigma(R) = 1$. 

In the sequel, we denote by $|E|$ the Lebesgue (outer) measure of a set $E\subseteq\R^2$ and, for a measurable set $E\subseteq\R^2$ with nonzero finite measure and $f\in L^1(E)$ we write:
$$
\strokedint_E f:=\frac{1}{|E|}\int_E f.
$$
When convenient, we shall also write $f_E:=\strokedint_E f$.

\subsection{Definitions and pointwise properties of moderated strong maximal operators}
\begin{Definition} 
\label{def-Mphi}
By a \emph{moderating function}, we will mean a nondecreasing function $\varphi: [1,\infty) \to [1,\infty)$ satisfying $\varphi(1)=1$. We shall say that a moderating function $\varphi$ is \emph{sublinear} in case it satisfies moreover $\varphi(t)\leq t$ for all $t\geq 1$.

Given a moderating function $\varphi$,
we define a maximal operator $\Mphi$ by letting, for $f:\Rtwo \to\R$ locally integrable and $x\in\Rtwo$:
$$
\Mphi f(x):=\sup_{\begin{subarray}{c} R\in\calR\\ R\ni x\end{subarray}} \left[ [\varphi(\sigma(R))]^{-1} \strokedint_R |f|\right].
$$
We will denote the special cases $\varphi(s) = s^\alpha$, $0\leq\alpha\leq 1$, $\varphi(s) = 1 + \log s$ and $\varphi(s)=1+\max (1,\log\log s)$, 
by $\Malpha$, $\Mlog$ and $M_{\log\log}$, respectively.
\end{Definition}

\begin{Remark}
While in the special cases we consider the moderating function $\varphi$ will always be continuous, this assumption is not included in Definition~\ref{def-Mphi}.  Even without this assumption, the maximal function $\Mphi f$ is lower semicontinuous.  To see this, note that the level sets $\{x \in \R^2: \Mphi f (x) > \lambda\}$, $\lambda \in \R$, are identical to those of the maximal function obtained by replacing, in the definition of $\Mphi$, closed rectangles by open ones (the level sets of such an uncentered maximal function being open by definition).
Indeed, every open rectangle can be replaced by its closure without changing the average or eccentricity. Conversely, by the continuity of averages, every closed rectangle $R$ with $\varphi(\sigma(R))^{-1} \strokedint_R |f| > \lambda$ can be replaced by a slightly larger open dilate of the same eccentricity and arbitrarily close average. 
\end{Remark}

Let us also make a small remark about sublinear, concave moderating functions that will be useful in the sequel (this is probably well-known, but we note it here for the sake of completeness).
\begin{Remark}\label{rmk.sublinear}
 Assume that $\varphi$ is a concave moderating function that is also sublinear. Under those assumptions, the function
 $$
 (1,+\infty)\to \R, t\mapsto \frac{\varphi(t)-\varphi(1)}{t-1}
 $$
 is nonincreasing, so that there holds, using the sublinearity assumption:
 $$
 0\leq \varphi'_+(1)=\lim_{t\to 1^+}\frac{\varphi(t)-\varphi(1)}{t-1}\leq 1.
 $$
 It is now classical to see that the map $$
 \tilde{\varphi}:\R\to\R, t\mapsto \begin{cases}
     t&\text{if }t\leq 1,\\
     \varphi(t)&\text{if }t\geq 1,
 \end{cases}
 $$
 is also concave (it is the minimum of the identity function and the extension of $\varphi$ to the left of $1$ using an affine function of slope $\varphi'_+(1)$ taking the value $1$ at $1$). So there holds, for $t\geq 1$ and $x\geq 1$:
 $$
 \frac 1t \varphi(tx)=\frac 1t \tilde{\varphi}(tx)+\left(1-\frac 1t \right)\tilde{\varphi}(0)
 \leq \tilde{\varphi}\left[\left(1-\frac 1t \right)0+\frac 1t \cdot tx \right]=\tilde{\varphi}(x)=\varphi(x),
 $$
 yielding, for all $t,x\geq 1$:
 \begin{equation}\label{eq.concave-sub}
 \varphi(tx)\leq t\varphi(x).
 \end{equation}
 \end{Remark}
 
\begin{Lemma}
\label{lem-Mphi}
Using the notation in Definition~\ref{def-Mphi}, we have
$$\Malpha f \le C_\alpha \Mlog f, \quad  0 < \alpha \le 1, f \in \Loneloc(\Rtwo).$$
Moreover, for any moderating functions $\varphi, \psi$ as in Definition~\ref{def-Mphi} with $\varphi(t) \le \psi(t)$, denoting by  $\MHL$ the usual (square, uncentered) Hardy-Littlewood maximal operator and by $\Ms$ the strong maximal operator on $\Rtwo$, we have
$$\MHL f = M_1 f \le M_\psi f \le \Mphi f \le M_0 f = \Ms f, \quad f \in \Loneloc(\Rtwo).$$
As a consequence $\Mphi$ is bounded on $\Lp(\Rtwo)$, $1 < p \le \infty$.
\end{Lemma}

\begin{proof}
The first inequality is just a consequence of the properties of the logarithm.

The relations $\Mphi f \le M_0 f = \Ms f$ follow from the assumption that $\varphi(s) \geq 1$ and by noting that $\alpha = 0$ corresponds to $\varphi \equiv 1$. 

To see $\MHL f \leq \Mphi$, we note that any square $Q$ parallel to the axes belongs to $\calR$, with $\varphi[\sigma(Q)] = \varphi(1) = 1$.

We now show $M_1 f \le \MHL f$. For an rectangle $R$, denote by $Q_R$ a square containing $R$ and having sidelength $L(R)$. Observe first that one has $|Q_R|= [L(R)]^2 =\sigma(R)|R|$; one can then compute:
$$
\sigma(R)^{-1}\strokedint_R |f| = \frac{1}{|Q_R|}\int_R |f|\le \frac{1}{|Q_R|} \int_{Q_R} |f|\le \MHL f(x), \quad x \in R.
$$
Hence $M_1 f(x)\leq \MHL f(x)$.
\end{proof}

\begin{Remark}
\label{rmk.higherdim}
One can extend the results of Lemma~\ref{lem-Mphi} to dimension $n > 2$ by considering rectangular boxes (or $n$-intervals) and cubes instead of rectangles and squares.
In particular, denoting by $\sigma(R)$ the ratio $L(R)/\ell(R)$ of the longest to the shortest sidelength, one has $\MHL = M_\varphi$ corresponding to a moderating function satisfying $\varphi(t) \ge t^{n-1}$.
\end{Remark}

For $0<\alpha<1$, the maximal function $\Malpha$ is in general \emph{not} pointwise comparable with $\MHL$. This is what the next proposition shows more generally for any moderating function that grows slower than linearly.

\begin{Proposition}
\label{prop.pointwise}
Let $Q_0:=[0,1]^2$ be the unit square in $\R^2$ and let $\varphi$ be a moderating function as above.
If one has 
$\liminfe_{t\to\infty} \frac{\varphi(t)}{t}=0$, then there exists \emph{no} constant $c>0$ for which one has $M_\varphi \chi_{Q_0} \leq cM_{HL}\chi_{Q_0}$ a.e. on $\R^2$.
\end{Proposition}
\begin{proof}
Write $f:=\chi_{Q_0}$, assume one has $\liminfe_{t\to\infty} \frac{\varphi(t)}{t}=0$ and choose a sequence $(t_k)\subseteq (2,\infty)$ satisfying $t_k\to \infty$ and $t_k^{-1}\varphi(t_k)\to 0$, $k\to \infty$.

For $(x,y)\in A_k:= [t_k-1,t_k]\times [0,1]$, observe that on the one hand one can show that the value of $M_{HL}f(x)$ is obtained by computing the average of $f$ on the square $[0,x]^2$:
$$
M_{HL} f(x,y)= \frac{1}{x^2}\leq \frac{1}{(t_k-1)^2}.
$$
On the other hand, one can compute the moderated average on the rectangle $[0,x]\times [0,1]$ to get:
$$
M_\alpha f(x,y)\geq \frac{1}{\varphi(x)}\cdot \frac{1}{x}\geq \frac{1}{t_k\varphi(t_k)}.
$$
Now if there was a constant $c>0$ for which $M_\varphi \chi_{Q_0} \leq cM_{HL}\chi_{Q_0}$ held a.e.\ on $\R^2$, there would hold for each $k$ and a.e.\ $(x,y)\in A_k$:
$$
0<\frac 1c \leq \frac{M_{HL} f(x,y)}{M_\varphi f(x,y)} \leq \frac{t_k\varphi(t_k)}{(t_k-1)^2}
= \left(\frac{t_k}{t_k-1}\right)^2\cdot \frac{\varphi(t_k)}{t_k},
$$
which would contradict our choice of the sequence $(t_k)$ for $k$ sufficiently large.
\end{proof}

\subsection{Weak-type boundedness of moderated strong maximal operators}\label{sec.weak-beh}

While pointwise the moderated maximal functions $\Mphi f$ are for the most part not comparable, we shall now see that their boundedness properties can be shared over large classes of moderating functions $\varphi$.

First of all, given $1<p\leq\infty$, the inequality $M_\varphi f\leq M_{st} f$, valid everywhere on $\R^2$ as established above, implies that $M_\varphi$ is (strongly, and hence also weakly) bounded in $L^p(\R^2)$; it also enjoys~---~as does $M_{st}$~---~a weak inequality of the following form for any $f\in L^1_{loc}(\R^2)$ and $\lambda>0$:
$$
|\{M_\varphi f>\lambda\}|\leq C\int_{\R^2} \frac{|f|}{\lambda}\left(1+\log_+ \frac{|f|}{\lambda}\right).
$$
Such inequality is a weak type inequality for $M_\varphi$ in the Orlicz space $L\log L(\R^2)$.

Using a simple estimate (Lemma~\ref{lem.HL-sigma} below), one can show a weak $(1,1)$ estimate for moderated strong maximal operators $\Mphi$ under a nice condition on the moderating function~---~this will be our Proposition~\ref{prop.somme-phi} below, the special case $\varphi(t) = t^\alpha$ of which was given in \cite{DST}.

\begin{Lemma}\label{lem.HL-sigma}Given $\tau\geq 1$, denote  by $\calR_\tau\subseteq \calR$ the collection of all rectangles parallel to the coordinate axes, whose eccentricities are bounded from above by $\tau$. Then the associated Hardy-Littlewood-type maximal operator $M_{HL,\tau}$ defined by:
$$
M_{HL,\tau} f(x):=\sup_{x\in I\in\calR_\tau} \strokedint_R |f|,
$$
satisfies the following weak-type $(1,1)$-inequality for each $f$ and $\lambda>0$:
$$
|\{M_{HL,\sigma} f>\lambda\}|\leq 9\tau\cdot\frac{\|f\|_1}{\lambda}.
$$
\end{Lemma}
\begin{proof}
Fix a locally integrable function $f$.
For $x\in \R^2$ and $R\in\calR_\tau$, denote by $Q_R$ a square of side $L(R)$ containing $R$, and observe that one has:
$$
|Q_R|=[L(R)]^2=\sigma(R) |R|\leq \tau |R|.
$$
There hence holds:
$$
\strokedint_R |f|\leq \frac{|Q_R|}{|R|} \strokedint_{Q_R} |f|\leq \tau M_{HL}f(x).
$$
One thus has $M_{HL,\tau}f(x)\leq \tau M_{HL}f(x)$. That is $M_{HL,\tau}f\leq M_{HL}f$ everywhere on $\R^2$, from which the desired inequality readily follows since $M_{HL}$ enjoys a weak type $(1,1)$ inequality with constant $3^2=9$.
\end{proof}

The next result generalizes the weak inequality proved in \cite{DST} for the special case $\varphi(t) = t^\alpha$; the proof of the general case is provided here for the sake of completeness.
\begin{Proposition}\label{prop.somme-phi}
Assume that $\varphi: [1,\infty)\to [1,\infty)$ is nondecreasing and satisfies:
\begin{equation}\label{eq.somme-phi}
\sum_{k=0}^\infty\frac{1}{\varphi(2^k)}<\infty.
\end{equation}
Then the maximal operator $M_\varphi$ is of weak-type $(1,1)$.
\end{Proposition}
\begin{Remark}\label{rmk.somme-phi}
Observe that condition \eqref{eq.somme-phi} is equivalent to the following integral one:
\begin{equation}\label{eq.somme-phi-2}
\int_1^\infty \frac{1}{\varphi(x)}\frac{dx}{x}<\infty.
\end{equation}
\end{Remark}
\begin{proof}
We follow here the strategy of \cite[Lemma 3.1]{DST}. Define $\calR_h:=\{R\in \calR: \ell_1(R)\geq \ell_2(R)\}$ and $\calR_v:=\calR\setminus\calR_h$ and
introduce the corresponding horizontal and vertical maximal functions $M_\varphi^h$ and $M_\varphi^v$ defined for $f \in L^1_{\loc}(\R^2)$ and $x\in\R^n$ by:
$$
M_\varphi^h f(x):=\sup_{x\in R\in\calR_h} \frac{1}{\varphi[\sigma(R)]|R|}\int_R |f|\quad\text{and}\quad
M_\varphi^v f(x):=\sup_{x\in R\in\calR_v} \frac{1}{\varphi[\sigma(R)]|R|}\int_R |f|.
$$
Writing, for any $f\in L^1_{\loc}(\R^2)$:
$$
M_\varphi f=\max(M_{\varphi}^h,M_{\varphi}^v),
$$
in order to show that $M_\varphi$ is of weak-type $(1,1)$, it is hence sufficient to show that both $M_\varphi^h$ and $M_\varphi^v$ are. In the sequel, we only consider the case of $M_\varphi^h$, the case of $M_\varphi^v$ being virtually identical.

Observe that we have, for any  $f \in L^1_{\loc}(\R^2)$ and $x\in\R^2$:
\begin{equation}
M_\varphi^h f(x)
= \sup_{k\in\N} \sup_{\begin{subarray}{c} x\in R\in\calR_h\\ \sigma(R)\in [2^k,2^{k+1})\end{subarray}} \left[\frac{1}{\sigma(R)}\strokedint_R |f|\right]
\le
\sup_{k\in\N}\left[\frac{1}{\varphi(2^k)} M_k^hf(x)\right],\label{eq.mphih}
\end{equation}
where we defined, for each $k\in\N$, the maximal operator $M_k^h$ by:
$$
M_k^hf(x):=\sup_{\begin{subarray}{c} x\in R\in\calR\\ \sigma(R)\in [2^k,2^{k+1})\end{subarray}} \strokedint_R |f|.
$$

\begin{Claim}\label{claim.mk}
Given $k\in\N$ and the linear map $T_k:\R^2\to\R^2, (x_1,x_2)\mapsto (x_1,2^k x_2)$, one has, everywhere on $\R^2$, for any $f \in L^1_{\loc}(\R^2)$:
$$
M_k^h f\leq [M_{HL,2}(f\circ T_k^{-1})]\circ T_k,
$$
where $M_{HL,2}$ is defined as in Lemma~\ref{lem.HL-sigma} above.
\end{Claim}
\begin{proof}[Proof of the claim]
Given $g\in L^1_{\loc}(\R^2)$, start by writing, using the change of variables formula, for any $R\in\calR_h$:
\begin{equation}\label{eq.T_k}
\strokedint_R |g\circ T_k|=\frac{1}{2^k|R|} \int_{T_k(R)} |g|=\strokedint_{T_k(R)} |g|.
\end{equation}
Fix now $R\in\calR_h$ satisfying $\sigma(R)\in [2^k,2^{k+1})$. Rewriting this as $2^k\leq \frac{L(R)}{\ell(R)}=\frac{\ell_1(R)}{\ell_2(R)}\leq 2^{k+1}$, there holds:
$$
\ell_2(T_k(R))=2^k\ell_2(R)\leq \ell_1(R)=\ell_1[T_k(R)]\leq 2\cdot 2^k\ell_2(R)= 2\ell_2[T_k(R)],
$$
and hence also:
$$
\sigma[T_k(R)]=\frac{\ell_1[T_k(R)]}{\ell_2[T_k(R)]}\leq 2.
$$
Given $x\in\R^2$ and $R\in\calR_h$ with $R\ni x$ and $\sigma(R)\in [2^k,2^{k+1})$, we also have $T_k(R)\ni T_k(x)$; it hence follows from \eqref{eq.T_k} and from the above observations that one has, for any $g\in L^1_{\loc}(\R^2)$:
$$
\strokedint_R |g\circ T_k|=\strokedint_{T_k(R)} |g|\leq M_{HL,2} (g)[T_k(x)].
$$
Taking the upper bound on all $R\in\calR_h$ satisfying $R\ni x$ and $\sigma(R)\in [2^k,2^{k+1})$, we get:
$$
M_k^h (g\circ T_k)(x)\leq M_{HL,2} (g)[T_k(x)].
$$
Applying the last inequality to $g=f\circ T_k^{-1}$ yields the claim.
\end{proof}

Let us come back to showing that $M_\varphi^h$ is of weak type $(1,1)$. To this purpose, fix $f\in L^1(\R^2)$ and $\lambda>0$ and write, using \eqref{eq.mphih}:
\begin{equation}\label{eq.inclusion-mk}
\{M_\varphi f>\lambda\}\subseteq\bigcup_{k\in\N}\left\{M_k^h f> \lambda\varphi(2^k)\right\}.
\end{equation}
For $k\in\N$, one computes using Claim~\ref{claim.mk} and Lemma~\ref{lem.HL-sigma}:
\begin{multline*}
\left| \left\{M_k^h f> \lambda\varphi(2^k)\right\}\right|\leq 
\left|\left\{ [M_{HL,2}(f\circ T_k^{-1})]\circ T_k> \lambda \varphi(2^k)\right\}\right|
\\=\left|T_k^{-1}\left(\left\{ [M_{HL,2}(f\circ T_k^{-1})]> \lambda \varphi(2^k)\right\}\right)\right|
\leq 2^{-k}\cdot \frac{18}{\lambda \varphi(2^k)}\|f\circ T_k^{-1}\|_1.
\end{multline*}
Combining this with \eqref{eq.inclusion-mk} and applying the change of variables formula finally yields:
$$
|\{M_\varphi f>\lambda\}|\leq \frac{18}{\lambda}\sum_{k=0}^\infty\frac{\|f\circ T_k^{-1}\|_1}{2^k\varphi(2^k)}=\frac{18}{\lambda}\cdot \|f\|_1\cdot \sum_{k=0}^\infty\frac{1}{\varphi(2^k)}.
$$
The proof is now complete.
\end{proof}

We now have as a corollary the result of \cite{DST}:
\begin{Corollary}
For any $0<\alpha\leq 1$, the moderated maximal operator $M_\alpha$ has weak type $(1,1)$.
\end{Corollary}
\begin{proof}
It suffices to observe that \eqref{eq.somme-phi} is satisfied with $\varphi(t)=t^\alpha$ and to use Proposition~\ref{prop.somme-phi}.
\end{proof}

We observe that in Proposition~\ref{prop.somme-phi}, condition \eqref{eq.somme-phi} does \emph{not} hold for $\varphi(s) = 1 + \log s$; we shall see below (see Corollary~\ref{cor.mlog-w-1-1} and Proposition~\ref{prop.mlog-not-wpp}) that, in fact, $M_{\log}$ is \emph{not} of weak type $(1,1)$, and even not of weak type $(\Phi,\Phi)$ for $\Phi(t)=o(t\log \log t)$ when $t\to\infty$ (here $\Phi$ denotes an Orlicz function).

Before discussing this specific case, let us formulate a result showing that a class of moderated strong maximal operators fail to satisfy a weak-type $(1,1)$ inequality.
\begin{Proposition}
\label{prop.not-w-1-1}
Assume that $\varphi:[1,\infty)\to [1,\infty)$ is a moderating function and that a real number $a\geq 1$ and a nondecreasing function $\psi:[a,\infty)\to [1,\infty)$ are such that, when $t\to\infty$, one has:
\begin{equation}\label{eq.oint}
\sup_{x\in [a,t]}\frac{\varphi[x^2\psi(x)]}{\psi(x)} = o\left(\int_a^t \frac{dx}{x\psi( x)}\right).
\end{equation}
Under those assumptions, the moderated strong maximal operator $M_{\varphi}$ fails to be of weak-type $(1,1)$.
\end{Proposition}
\begin{proof}
Define for $t>a$ the two sets:
$$
\Theta_t:=[0,a]\times [0, [t\psi(t)]^{-1}],
$$
and:
$$
\Gamma_t:=\{(x,y)\in\R^2: a\leq x\leq t, 0\leq y\leq [x\psi(x)]^{-1}\}.
$$
Observe that one has, on the first hand, for any $t>a$:
$$
|\Gamma_t|=\int_a^t \frac{dx}{x\psi( x)}.
$$
Define also $\Lambda_t:=\sup_{x\in [a,t]}\frac{\varphi[x^2\psi(x)]}{\psi(x)}$.
\begin{Claim}
    For each $t>a$ and each $(x,y)\in \Gamma_t$, there holds $M_\varphi\chi_{\Theta_t}(x,y)\geq \frac{|\Theta_t|}{\Lambda_t}$.
\end{Claim}
\begin{proof}[Proof of the claim]
Fix $t>a$ and $(x,y)\in \Gamma_t$. Define the rectangle $R_x:=[0,x]\times [0,[x\psi (x)]^{-1}]$, observe it contains $(x,y)$ by the definition of $\Gamma_t$ and that one has:
$$
|R_x|=\frac{1}{\psi(x)},\qquad \sigma(R_x)=x^2\psi( x),
$$
and hence also:
$$
\varphi[\sigma(R_x)] |R_x|=\frac{\varphi[x^2\psi(x)]}{\psi(x)}\leq \Lambda_t.
$$
One can then compute (observing that one has $\Theta_t\subseteq R_x$):
$$
M_{\varphi} \chi_{\Theta_t}(x,y)\geq \frac{1}{\varphi[\sigma(R_x)]\cdot |R_x|}\cdot \int_{R_x} \chi_{\Theta_t}\geq \frac{1}{\Lambda_t}\cdot |\Theta_t|,
$$
which completes the proof of the claim.
\end{proof}

 Let us now proceed towards a contradiction and assume that $M_{\varphi}$ were to enjoy a weak-type $(1,1)$ inequality; there would hence exist a constant $C>0$ such that, for any $t>a$, one would have:
$$
|\Gamma_t|\leq \left|\left\{M_\varphi\chi_{\Theta_t}\geq \frac{|\Theta_t|}{\Lambda_t}\right\}\right|\leq C\cdot \frac{\Lambda_t}{|\Theta_t|}\cdot \|\chi_{\Theta_t}\|_1=C\Lambda_t,
$$
which is absurd since hypothesis \eqref{eq.oint} precisely means that one has $\Lambda_t=o(|\Gamma_t|)$ when $t\to\infty$.
\end{proof}

\begin{Corollary}\label{cor.mlog-w-1-1}
    The maximal operator $M_{\log}$ fails to enjoy a weak-type $(1,1)$ inequality. Furthermore, $M_\varphi$, where $\varphi(t)=1+\log t\log\log t$ for $t\geq e^e$, also  fails to enjoy a weak-type $(1,1)$ inequality.
\end{Corollary}
\begin{proof}
    It suffices to apply Proposition~\ref{prop.not-w-1-1} to $a:=e$, $\varphi(t)=1+\log t$ and $\psi(x)=\log x$ in the first case, and to $a:=e^e$, $\varphi$ and $\psi(x)=\log x\log\log x$ for $x\geq a$ in the second.
\end{proof}

We now show that one can strengthen the conclusion of Corollary~\ref{cor.mlog-w-1-1} in the case of the logarithmically moderated strong maximal function $M_{\log}$. If $\Phi$ is a Young function, recall that a maximal operator $M$ is said to enjoy a weak type inequality in the Orlicz space $L^\Phi(\R^2)$ (sometimes called a weak type $(\Phi,\Phi)$ inequality) if there holds, for any $f$ and any $\lambda>0$:
$$
|\{Mf>\lambda\}|\leq\int_{\R^2} \Phi\left(\frac{C|f|}{\lambda}\right).
$$
When $\Phi(t)=t^p$ for some finite $p\geq 1$, this is exactly what one calls a weak type $(p,p)$ inequality.

\begin{Proposition}\label{prop.mlog-not-wpp}
    The maximal operator $M_{\log}$ fails to enjoy any weak type $(\Phi,\Phi)$ inequality, if $\Phi$ is a Young function satisfying $\Phi(t)=o(t\log\log t)$ when $t\to\infty$.
\end{Proposition}
\begin{proof}
    We are dealing with the case of the moderating function $\varphi:[1,\infty)\to [1,\infty)$ defined by $\varphi(t):=1+\log t$ for $t\geq 1$;  define also the auxilliary function $\psi: [e,\infty)\to [1,\infty)$ by $\psi(x):=\log x$ for $x\geq e$ and keep all the notations introduced in the proof of Proposition~\ref{prop.not-w-1-1} for these functions $\varphi$, $\psi$ and $a:=e$.
    Compute, in this case, for $t>e$:
    $$
|\Gamma_t|=\int_e^t \frac{dx}{x\log x}=\log\log t-\log \log e=\log\log t,
$$
and observe that for $(x,y)\in \Gamma_t$ one has $
|\Theta_t|=|[0,a]\times [0, [t\psi(t)]^{-1}]| = e [t\log(t)]^{-1},
$ and therefore:
$$
M_{\log} \chi_{\Theta_t}(x,y)\geq \frac{1}{\varphi[\sigma(R_x)]\cdot |R_x|}\cdot \int_{R_x} \chi_{\Theta_t}\geq \frac{1}{4}\cdot\frac{e}{t\log t},
$$
where we have used the following estimate:
$$
\varphi[\sigma(R_x)] |R_x|=(1+2\log x +\log \log x)\cdot \frac{1}{\log x}=2+\frac{1}{\log x} +\frac{\log\log x}{\log x}\leq 4\quad \mbox{for } x>e.
$$

    Now let $\Phi$ be a Young function as in the statement of the proposition. If $M_\varphi$ were to enjoy a weak type $(\Phi,\Phi)$ inequality, there would exist a constant $C>0$ such that, for any $t>e$, one has:

\begin{multline*}
\log\log t=|\Gamma_t|\leq \left|\left\{ M_{\log} \chi_{\Theta_t}\geq  \frac{e}{4t\log t}\right\}\right|\leq\int_{\R^2} \Phi(4e^{-1}Ct\log t\chi_{\Theta_t})=\frac{e\Phi(4e^{-1}C t\log t)}{t\log t}\\=
\underbrace{\frac{\Phi(4e^{-1}C t\log t)}{4e^{-1}Ct\log t \log\log (4e^{-1}Ct\log t)}}_{A(t)}\cdot \underbrace{4C\log\log (4e^{-1}Ct\log t)}_{B(t)}.
\end{multline*}
Yet one has $A(t)=o(t)$ for $t\to\infty$ by hypothesis, and $B(t)=O(\log\log t)$ for $t\to\infty$; this is absurd.
\end{proof}

We are now fully ready to give a proof of Theorem~\ref{thm.main-1}.
\begin{proof}[Proof of Theorem~\ref{thm.main-1}]
Combining Proposition~\ref{prop.somme-phi} and Remark~\ref{rmk.somme-phi}, we get the first part of the statement in Theorem~\ref{thm.main-1}. The second part of the statement follows from applying Proposition~\ref{prop.not-w-1-1} to $\varphi$, $a\geq 1$ large enough and $\psi$ the restriction of $\varphi$ to $[a,\infty)$, since it then occurs that $\int_a^t \frac{dx}{x\varphi(x)}\to\infty$, $t\to\infty$ while there holds, by hypothesis:
$$
\sup_{x\in [a,t]}\frac{\varphi[x^2\varphi(x)]}{\varphi(x)}<\infty.
$$
The proof is thus complete.
\end{proof}

\section{Moderated strong BMO spaces}
\label{sec:moderatedBMO}
We now turn from the $p = 1$ to the $p = \infty$ endpoint, or more precisely to spaces of functions of bounded mean oscillation.  We start by defining their moderated version in a manner analogous to what we did with the maximal functions.

\begin{Definition}
\label{def-BMOphi}
Given a moderating function $\varphi: [1,\infty) \to [1,\infty)$, we say that a locally integrable function $f:\R^2\to\R$ belongs to $\BMOphi$ if one has:
 $$
 \|f\|_\BMOphi := \sup_{R\in\calR} [\varphi(\sigma(R))]^{-1} \cO(f,R)<\infty,
 $$
 where for each $R\in\calR$, one defines:
 $$
  \cO(f,R):=\strokedint_R \left|f-f_R\right|.
 $$
 We will denote the special cases $\varphi(s) = 1$ by $\BMOs$, the space of functions of bounded mean oscillation on rectangles, known as strong BMO, $\varphi(s) = s^\alpha$, $0\leq\alpha\leq 1$ by $\BMOalpha$, and $\varphi(s) = 1 + \log s$ by $\BMOlog$.  As usual, we denote by $\BMO$ the  space of functions of bounded mean oscillation on squares parallel to the axes, as originally defined by John and Nirenberg \cite{JN}.
 \end{Definition}
 
\begin{Lemma}
\label{lem.BMOphi}
Using the notation in Definition~\ref{def-BMOphi}, we have
$$\|f\|_\BMOalpha  \le C_\alpha \|f\|_\BMOlog, \quad  0 < \alpha \le 1, f \in \Loneloc(\Rtwo).$$
Moreover, for any $\varphi$ as in Definition~\ref{def-BMOphi}, 
we have
$$\frac{1}{2}\|f\|_{\BMO_1} \le \|f\|_{\BMO} \le  \|f\|_\BMOphi \le  \|f\|_{\BMOs} =  \|f\|_{\BMO_0}, \quad f \in \Loneloc(\Rtwo).$$
As a consequence 
\begin{equation}
\BMOs(\Rtwo) = \BMO_0(\Rtwo) \subset \BMOphi(\Rtwo) \subset \BMO_1(\Rtwo) = \BMO(\Rtwo).
\end{equation}
Morevoer, thanks to the John-Nirenberg inequality, all these spaces are contained in $\Lploc(\Rtwo)$ for $1 \le p < \infty$.
\end{Lemma}

\begin{proof}
Using the properties of $\varphi$, as in the proof of Lemma~\ref{lem-Mphi}, we immediately get all the inequalities except for $\|f\|_{\BMO_1} \le 2\|f\|_{\BMO}$.  
 To see this let  $R\in\calR$ be a rectangle and again denote by $Q_R$ a square containing $R$ with sidelength $L(R)$.
 Using once more the fact that  $|Q_R|=\sigma(R)|R|$, we see that:
$$\strokedint_{R} |f- f_{Q_R}|= \frac{\sigma(R)}{|Q_R|}\int_R \left| f-f_{Q_R}\right| \le
  \frac{\sigma(R)}{|Q_R|}\int_{Q_R} \left| f-f_{Q_R}\right|\le  \sigma(R) \|f\|_{\BMO}.
$$
Recalling that for any constant $c$ we have the inequality:
 \begin{equation}
 \label{eqn-const}
 \strokedint_R |f-f_R|\leq \strokedint_R |f-c|+|f_R - c| \le 2\strokedint_R |f-c|
 \end{equation}
 and letting $c =  f_{Q_R}$, we get:
 $$
\cO(f,R) \leq 2\sigma(R) \|f\|_{\BMO}.
 $$
 Dividing by $\sigma(R)$ and taking the supremum over all $R \in \calR$ yields the desired inequality.
\end{proof}

The following result shows that, for $0<\alpha\leq 1$, all $\BMO_\alpha$ spaces are identical (and equal to the classical $\BMO$).  While this will follow from the stronger results later in the section, we include its proof as an illustration of the use of the John-Nirenberg inequality.

\begin{Proposition}
\label{prop.BMOalpha}
For each $0<\alpha\leq 1$, one has $\BMO_\alpha(\R^2)=\BMO_1(\R^2)=\BMO(\R^2)$ and there holds, for any $f\in \BMO$:
$$
\|f\|_{\BMO}\leq \|f\|_{\BMO_\alpha}\leq C_\alpha \|f\|_{\BMO},
$$
where $C_\alpha>0$ is a constant independent of $f$.
\end{Proposition}
\begin{proof}
Fix $0<\alpha\leq 1$ and $f\in BMO(\R^2)$. For $R\in\calR$, again applying \eqref{eqn-const} with $c = f_{Q_R}$, where $Q_R$ is a square containing $R$ with area $\sigma(R)|R|$, and using Jensen's inequality with the convex function $t \to t^p$, $p=\frac{1}{\alpha}$, we obtain:
$$
\cO(f,R)\le 2\fint_R |f-f_{Q_R}| \le 2\left(\fint_R |f-f_{Q_R}|^{\frac{1}{\alpha}}\right)^\alpha
\le 2|R|^{-\alpha}\left(\int_{Q_R}|f-f_{Q_R}|^{\frac{1}{\alpha}}\right)^\alpha.
$$
One thus has:
\begin{equation}
\frac{1}{[\sigma(R)]^\alpha}\cO(f,R)\leq \frac{2}{[\sigma(R)|R|]^\alpha} \|f-f_{Q_R}\|_{L^{\frac{1}{\alpha}}(Q_R)}
=2 \left(\frac{1}{|Q_R|}\int_{Q_R} |f-f_{Q_R}|^{\frac{1}{\alpha}}\right)^\alpha
\le C_\alpha\|f\|_{\BMO},
\end{equation}
where in the last inequality we have used the equivalence between the $\BMO$ and $L^{\frac{1}{\alpha}}-\BMO$ norms on $\BMO$ given by the John-Nirenberg inequality.

Taking the supremum over all $R \in \calR$, we see that $f\in \BMO_\alpha$ and:
$$
\|f\|_{\BMO_\alpha}\leq 2C_\alpha \|f\|_{\BMO}.
$$

On the other hand, since squares belong to $\calR$ and have eccentricity $1$, one has $\BMO(\R^2)\subseteq \BMO_\alpha(\R^2)$ 
with 
$
\|f\|_{\BMO}\leq \|f\|_{\BMO_\alpha}
$
for all $f \in \Loneloc(\R^2)$.
\end{proof}

\begin{Remark}
A similar computation to the one made in the above proof 
shows that one has, for $0<\alpha\leq 1$ and $f \in L^{1/\alpha}_{\loc}(\R^2)$:
$$
M_\alpha f\leq \left[\MHL\left(|f|^{\frac{1}{\alpha}}\right)\right]^\alpha.
$$
However, as shown in Proposition~\ref{prop.pointwise}, when $\alpha < 1$, one cannot replace the right-hand-side by  $\MHL f$.
\end{Remark}

\begin{Remark}
\label{rmk.higherdimBMO}
Analogously to Remark~\ref{rmk.higherdim}, we point out that one can extend the results of Lemma~\ref{lem.BMOphi} and Proposition~\ref{prop.BMOalpha} to dimension $n > 2$ by considering $\sigma(R)^{n-1}$ instead of $\sigma(R)$, and noting that the corresponding cube $Q_R$ has volume $\sigma(R)^{n-1}|R|$. The proof of  Proposition~\ref{prop.BMOalpha} can then be modified by applying Jensen's inequality with the convex function $t \to t^p$ where now $p=\frac{n-1}{\alpha}$.
\end{Remark}

\begin{theorem}
\label{thm.bmolog}
One has $\BMO_{\log} (\R^2)=\BMO(\R^2)$ and there exists a constant $C>0$ such that, for any $f\in \BMO(\R^2)$, one has:
$$
\|f\|_{\BMO_{\log}}\leq C \|f\|_{\BMO}.
$$
\end{theorem}
\begin{proof}
Fix $f\in L^1_{\loc}(\R^2)$ and a rectangle $R\in\calR$. We also define $n:=\lceil \sigma(R)\rceil\in\N^*$ (namely $n-1 < \sigma(R) \le n$) and let $\tilde{R}$ denote the rectangle concentric with $R$ dilated by a factor $n/\sigma(R)$ in the direction of its longest side 
(if $\sigma(R)$ is an integer just set $\tilde{R}:=R$). Then we have $L\left(\tilde{R}\right)=n\ell\left(\tilde{R}\right)=n\ell(R)$ and 
$$
\frac{\left|\tilde{R}\right|}{|R|}=\frac{n[\ell(R)]^2}{\sigma(R)[\ell(R)]^2}\leq \frac{\sigma(R)+1}{\sigma(R)}\leq 2.
$$
Combining this with \eqref{eqn-const} gives
$$
\strokedint_{R}|f-f_R|
\le 2\strokedint_R \left|f-f_{\tilde{R}}\right|
\le 4\strokedint_{\tilde{R}} \left| f-f_{\tilde{R}}\right|.
$$

Now divide $\tilde{R}$ into $n$ contiguous squares $Q_i$, $1\leq i\leq n$ (ordered in a natural fashion from left to right or bottom to top) of side $\ell(R)$ and observe that, again thanks to \eqref{eqn-const}, we have:
$$
\strokedint_{\tilde{R}} \left| f-f_{\tilde{R}}\right|
\le 2\strokedint_{\tilde{R}} \left| f-f_{Q_1}\right|,
$$
so that there holds:
\begin{equation}
\label{eq.ofI-Q1}
\cO(f,R)\leq 8\strokedint_{\tilde{R}} \left| f-f_{Q_1}\right|.
\end{equation}

Compute now, using the fact that $|Q_1| = |Q_i|$ for all $i = 2, \ldots, n$, that:
\begin{multline*}
\int_{\tilde{R}} \left| f-f_{Q_1}\right|=
\sum_{i=1}^n \int_{Q_i}\left| f-f_{Q_1}\right|
=|Q_1|\sum_{i=1}^n \strokedint_{Q_i} \left|f-f_{Q_1}\right|\\\leq |Q_1|
\sum_{i=1}^n \left[|f_{Q_i}-f_{Q_1}|+\strokedint_{Q_i} \left|f-f_{Q_i}\right|\right]\\
\leq n|Q_1|\|f\|_{BMO}+|Q_1|\sum_{i=1}^n \left|f_{Q_i}-f_{Q_1}\right|,
\end{multline*}
yielding (recall that $\left|\tilde{R}\right|=n |Q_1|$):
\begin{equation}
\label{eq.fQ1-sum}
\strokedint_{\tilde{R}} \left| f-f_{Q_1}\right|
\leq \|f\|_{BMO}+\frac 1n \sum_{i=2}^n \left|f_{Q_i}-f_{Q_1}\right|.
\end{equation}
For $2\leq i\leq n$, denote now by $\tilde{Q}_{1,i}$ a square of side $i\ell(R)$ containing both $Q_1$ and $Q_i$; it follows from \cite[Equation (2.3), p.~45]{JONES} (where one can take $c=15$) that one has both:
$$
\left|f_{Q_i}-f_{\tilde{Q}_{1,i}}\right|\leq c\log\left[2+\frac{\ell\left(\tilde{Q}_{1,i}\right)}{\ell(Q_i)}\right]\|f\|_{\BMO}
\leq c\log(2+i)\|f\|_{\BMO}
$$
and:
$$
\left|f_{Q_1}-f_{\tilde{Q}_{1,i}}\right|\leq c\log\left[2+\frac{\ell\left(\tilde{Q}_{1,i}\right)}{\ell(Q_1)}\right]\|f\|_{\BMO}
\leq c\log(2+i)\|f\|_{\BMO},
$$
so that there holds:
$$
\left| f_{Q_i}-f_{Q_1}\right|\leq \left|f_{Q_i}-f_{\tilde{Q}_{1,i}}\right|+\left|f_{Q_1}-f_{\tilde{Q}_{1,i}}\right|\leq 2c\log(2+i)\|f\|_{\BMO}.
$$
Combining  now \eqref{eq.ofI-Q1}, \eqref{eq.fQ1-sum} and the latter inequality yields:
\begin{multline*}
\frac{1}{1+\log[\sigma(R)]}\cO(f,R)\leq
8\|f\|_{\BMO}+16c\|f\|_{\BMO}\cdot \frac{1}{1+\log[\sigma(R)]}\cdot \frac{1}{n}\sum_{i=2}^n \log(2+i)\\
\leq \|f\|_{\BMO}\left\{ 8+16c \cdot\frac{\log[3+\sigma(R)]}{1+\log[\sigma(R)]}\right\}\leq 8(1+4c)\|f\|_{\BMO}.
\end{multline*}
One thus has $\|f\|_{\BMO_{\log}}\leq C\|f\|_{\BMO}$ for any $C\geq 8(1+4c)$ (as we mentioned before, one can take $c=15$ in Jones' estimate, and one can for example take $C=500$).  Taking the supremum over $R \in \calR$ concludes the proof. 
\end{proof}

The proof of the theorem yields the following corollary. In order to simplify its statement let us introduce the notation $A \lesssim B$ or $B \gtrsim A$ when there is a constant $C$ such that $A \le CB$.
\begin{Corollary}
\label{cor.MlogMHL}
Consider a function $f \in \BMO(\R^2)$ and a moderating function $\varphi$ satisfying $\varphi(t) \gtrsim 1 + \log t$.  Then one has $f \in \BMOphi(\R^2)$ with 
$$\|f\|_\BMOphi \lesssim \|f\|_\BMO.$$
Moreover, one has a pointwise inequality between the corresponding maximal operators:
$$\Mphi f \le \MHL f + C\|f\|_\BMO.$$
\end{Corollary}

\begin{proof}
Let $f \in \BMO(\R^2)$ and $R$ be a rectangle. First note that we then also have $|f| \in \BMO(\R^2)$ and $\cO(|f|,R) \le 2\cO(f,R)$ (see \cite[Example 4.11]{Shapes}).  Thus we may assume $f \ge 0$. 

In the conclusion of the proof of Theorem~\ref{thm.bmolog} above, it is shown that 
$$\cO(f,R) \le C(1 + \log \sigma(R))\|f\|_\BMO.$$
By the assumption on $\varphi$, the right-hand-side is dominated by a constant multiple of $\varphi(\sigma(R))\|f\|_\BMO$.  Dividing by $\varphi(\sigma(R))$ and taking the supremum over all rectangles $R \in \calR$ gives 
$$\|f\|_\BMOphi \lesssim \|f\|_\BMO.$$

 Now fix $x \in R$.  Following the notation in the proof of Theorem~\ref{thm.bmolog}, there is a square $Q_{i_*}$ in $\tilde{R}$, $i_* \in \{1,\ldots,n\}$, such that $x \in Q_{i_*}$.  Replacing $Q_1$ by $Q_{i_*}$ in the arguments of the proof above, we have, as in 
\eqref{eq.ofI-Q1},
$$|f_R - f_{Q_{i_*}}| \le |f_R - f_{\tilde{R}}| + |f_{\tilde{R}} - f_{Q_{i_*}}| \le 2\cO(f,\tilde{R}) + |f_{\tilde{R}} - f_{Q_{i_*}}| \le 10 \fint_{\tilde{R}}|f - f_{Q_{i_*}}|.$$
Continuing in the same way as in the proof of Theorem~\ref{thm.bmolog}, with the adjustment that now the square $\tilde{Q}_{1,i}$ containing both $Q_{i_*}$ and $Q_i$ has length $d(i, i_*)\ell(R)$, with $d(i, i_*)= |i - i_*| + 1$, and noting that $\sum_{i \neq i*} \log(2 + d(i, i_*)) \le \sum_{i =1}^n\log(2 + i)$, we get 
$$|f_R - f_{Q_{i_*}}| \le C(1 + \log \sigma(R))\|f\|_\BMO \le C'\varphi(\sigma(R))\|f\|_\BMO.$$
Dividing by $\varphi(\sigma(R))$ and using the fact that $\varphi \ge 1$ gives:
$$\varphi(\sigma(R))^{-1} f_R \le \varphi(\sigma(R))^{-1} f_{Q_{i_*}} + C'\|f\|_\BMO \le \MHL f(x) + C'\|f\|_\BMO.$$
Taking the supremum over all rectangles $R$ containing $x$ gives the result.
\end{proof}

Having identified $\BMOphi$ with $\BMO$ for a range of $\varphi$, we now want to provide examples to distinguish $\BMO, \BMOphi$ and $\BMOs$ for appropriate choices of $\varphi$, in the same spirit as Korenovskii's example \cite[Example~2.32]{Kor} distinguishing $\BMO$ from $\BMO_s$. This is what we shall develop now.

\begin{example}
\label{ex:Korenovskii}
In the unit square $Q_0 = [0,1]\times[0,1]$, consider the function 
$$h(x,y) = \min(f(x), g(y)),$$ 
with $f$ and $g$ strictly decreasing continuous functions from $[0,1]$ onto $[1,\infty]$, hence satisfying $f(1) = 1 = g(1)$, $f(0) = \infty = g(0)$.  We will need to refer to the regions
$$\cA := \{(x,y): f(x) > g(y)\}, \quad \cB := \{(x,y): f(x) \le g(y)\}$$
and the continuous function $\Phi(x) = g^{-1}(f(x))$ whose graph defines the curve $\gamma := \{(x,y): f(x) = g(y)\}$ which lies along the boundary between $\cA$ and $\cB$.  Note that for $(x,y) \in Q_0$,
$$(x,y) \in \cA \iff f(x) > g(y) \iff \Phi(x) = g^{-1}(f(x)) < y.$$

\begin{Claim}
$h \in \BMOs(Q_0)$ if and only if both $f, g \in \BMO([0,1])$.
\end{Claim}

\begin{proof} For a proof of the claim in one direction, namely starting with $f, g \in \BMO([0,1])$, see \cite[Proposition 6.1]{Shapes}, 
where one can let $f_1(x,y) = f(x), f_2(x,y) = g(y)$.  

For the converse, suppose $h \in \BMOs(Q_0)$. We first note that if a rectangle $R = I \times J \subset \cA$, then the oscillation 
$\cO(h, R) = \cO(g, J)$, and similarly if $R \subset \cB$ then $\cO(h, R) = \cO(f, I)$.  Thus for an interval $J \subset [0,1]$, in order to bound $\cO(g, J)$ by $\|h\|_\BMOs$, it suffices to find a rectangle $R = I \times J$ contained in $\cA$.  We do this for $J \subset [\epsilon, 1]$ with $\epsilon > 0$ by using the continuity of $\Phi$ at $0$ to take $\delta > 0$ such that $\Phi(x) < \epsilon$ on $[0,\delta]$. Letting $I = [0,\delta]$, we have $$(x,y) \in I \times J \implies y \ge \epsilon \implies g(y) \le g(\epsilon) < g(\Phi(x)) = f(x)
\implies (x,y) \in \cA.$$
If the left endpoint of $J$ is zero, we use the fact that $\cO(g, J) = \lim_{\epsilon \to 0} \cO(g, J \cap [\epsilon,1])$. An analogous argument using $\Phi^{-1}$ allows us to bound 
$\|f\|_\BMO$ by $\|h\|_\BMOs$.
\end{proof}

In view of the above claim, in order to obtain examples not in $\BMOs(Q_0)$, we will now assume $f \in \BMO([0,1])$ but $g \not\in \BMO([0,1])$. More specifically, we will consider functions of the form
$$f(x) = \omega\left(\log \frac e x\right), \quad g(y) = \frac 1{y^\beta}$$ 
for a well-chosen continuous strictly increasing function $\omega$ from $[1,\infty)$ onto itself, satisfying $\omega(t) \le t$, and $\beta > 0$. We will choose $\omega$ so that $f \in \BMO([0,1])$, but note that $g \notin \BMO([0,1])$ for any choice of $\beta$, and  for $\beta \ge 1$, $g$ is not even integrable on $[0,1]$. Nevertheless, we claim that $h \in \BMOphi(Q_0)$ for some $\varphi$ corresponding to the choice of $\omega$.  Korenovskii's example which is in $\BMO(Q_0)$ corresponds to $\omega(t) = t$  and $\beta = 1$. The general case $\beta > 0$ would correspond to the height of the rectangles in Korenovskii's construction being $\frac1{k^{1/\beta}}$ instead of $\frac1{k}$. Other possible choices of $\omega$ are $\omega(t) = t^\alpha, 0 < \alpha < 1$, or $\omega(t) = 1 + \log t$, which give $f$ with vanishing mean oscillation on $[0,1]$ (see \cite[Examples 4 and 5]{BrezisNirenberg}).

First note that $h$ is integrable.  Indeed, since both $f$ and $g$ are nonnegative on $Q_0$, we have that $h(x,y) \le f(x)$ implies $\int_{Q_0} h \le \int_0^1 f < \infty$ so $h \in \Lone(Q_0)$. 

We can now begin to bound the oscillation of $h$ on rectangles $R \subset Q_0$. Writing $R = [a, b] \times [c,d] $, we consider the vertex $(b,d)$ furthest from the origin and note that since both $f$ and $g$ are decreasing functions, we have 
$$h(x,y) = \min(f(x), g(y)) \ge \min(f(b), g(d)) = h(b,d)$$ 
for all $(x,y) \in Q$, and by continuity $h(b,d)$ is the essential infimum of $h$ on $R$. Applying 
\eqref{eqn-const}, we see that it suffices to estimate the {\em lower mean oscillation} of $h$ on $R$, namely
$$\int_R [h - \inf_R h| = \int_R [h(x,y) - h(b,d)] dxdy.$$
To do this, we need to determine the position of $(b,d)$ with respect to the two regions $\cA$ and $\cB$.

\begin{Claim}
If $(b,d) \in \cB$, then $\cO(h, R) \lesssim \|f\|_{\BMO([0,1])} + \|f\|_{L^1} + f(1/2)$. 
\end{Claim}

\begin{proof} In this case $h(b,d) = f(b)$ and we can write
$$\fint_R [h(x,y) - h(b,d)] dxdy \le  \fint_a^b [f(x) - f(b)] dx,$$
which is the lower oscillation of $f$ on $[a,b]$.  Since this is bounded by $\fint_a^b f$, if $b - a \ge 1/4$ we can bound it by $4\|f\|_{L^1}$, and if $a \ge 1/2$ we can bound it by $f(1/2)$. Thus it remains to consider the case where $a < 1/2$ and $b - a < 1/4$, for which $a + 2(b-a) < 1$.  Since $c = f(b)$ is a median value of $f$ on $\tilde{I} = [a,a + 2(b-a)]$, meaning $\fint_{\tilde{I}} |f - c|$ is minimal (see \cite[Proposition 4.8]{Shapes}), we have that 
$$\fint_a^b [f(x) - f(b)] dx \le 2 \fint_a^{a + 2(b-a)} |f(x) - c|\; dx \le 2\cO(f,\tilde{I}) \le 2\|f\|_{\BMO([0,1])}.$$
\end{proof}

\begin{Claim}
If $(b,d) \in \cA$ then 
$$\cO(h, R) \lesssim \|f\|_{\BMO([0,1])} + \|f\|_{L^1} + f(1/2) + 
\min(f(b), (d-c)f(b)^{1 + 1/\beta}).$$
\end{Claim}

\begin{proof} To derive this claim, instead of estimating the lower mean oscillation of $h$ on $R$, we split up $R$ into two rectangles $R = R_1 \cup R_2$ where $R_1 = [a,b] \times [\max(\Phi(b),c),d]$ and $R_2 = [a,b] \times [c,\Phi(b)]$ (possibly empty or degenerate). Then 
$$\fint_R |h - h(b,\Phi(b))|  = 
\frac{|R_1|}{|R|}\fint_{R_1} |h - h(b,\Phi(b))| + \frac{|R_2|}{|R|}\fint_{R_2} |h - h(b,\Phi(b))|,$$
where the second term is taken to be $0$ when $c \ge \Phi(b)$. If $c < \Phi(b)$, since $(b,\Phi(b))$ is the corner of $R_2$ furthest from the origin, the second term is the lower oscillation of $h$ on $R_2$, and since $(b,\Phi(b)) \in \cB$ we can apply the previous claim to bound this oscillation by 
a constant multiple of $\|f\|_{\BMO([0,1])} + \|f\|_{L^1} + f(1/2)$.

Similarly, we note that $h(b,\Phi(b))= g(\Phi(b)) \ge g(y) = h(x,y)$ for every $(x,y) \in R_1$, and therefore we can estimate the first term by:
$$\frac{|R_1|}{|R|}\fint_{R_1} |h - h(b,\Phi(b))| \le \fint_{R_1} [h(b,\Phi(b)) - h(x,y)] dx dy.$$
This is trivially bounded above by  $h(b,\Phi(b)) = g(\Phi(b)) = f(b)$.
Alternatively, we can use the Mean Value Theorem and the monotonicity of $g'$ to get
$$\fint_{R_1} [h(b,\Phi(b)) - h(x,y)]  dxdy \le  \fint_{\max(c,\Phi(b))}^d [g(\Phi(b)) - g(y)] dx = - \fint_{\max(c,\Phi(b))}^d g'(y_*)(y - \Phi(b))dy$$
$$\leq 
\beta\frac{d-c}{\Phi(b)^{\beta+1}} = \beta \frac{d-c}{(f(b)^{-1/\beta})^{\beta+1}}$$
Combining with the trival bound, we get $\min(f(b), (d-c)f(b)^{1 + 1/\beta})$.
\end{proof}

\begin{Claim}
If $(b,d) \in \cA$ then 
$$\cO(h, R) \lesssim \omega(\log \theta^{-1}(\sigma(R)))$$
for any function $\theta$ which is strictly increasing and continuous from $[1,\infty)$ onto itself, and satisfies $\theta(t) \lesssim t \left(\omega(\log t)\right)^{-(1 + 1/\beta)}$ for $t \in [e,\infty)$.
\end{Claim}

\begin{proof}
To show this claim we will consider two cases.
If $\frac{d - c}{b - a}\le \theta\left(\frac{e}{b}\right)$ we have 
$$(d-c)f(b)^{1 + 1/\beta} \le (b - a)\theta\left(\frac{e}{b}\right)\left(\omega(\log \frac e b)\right)^{1 + 1/\beta} \lesssim \frac b e \theta\left(\frac{e}{b}\right) \left(\omega(\log \frac{e}{b})\right)^{1 + 1/\beta},$$
which is bounded for $b \in (0,1]$ by the growth restriction on $\theta$ applied to $t = \frac e b$.

If $\frac{d - c}{b - a} > \theta\left(\frac{e}{b}\right)$, the fact that this quantity is at least $1$ means that  $\sigma(R) = \frac{d - c}{b - a}$ and $\log \theta^{-1}(\sigma(R)) > \log \frac{e}{b}$. 
Since $\omega$ is increasing, we get
$$f(b) = \omega(\log \frac{e}{b}) \le \omega(\log \theta^{-1}(\sigma(R))).$$
As the right-hand-side is at least $1$, we can combine both estimates with the previous claim to get 
$$\cO(h, R) \lesssim \|f\|_{\BMO([0,1])} + \|f\|_{L^1} + f(1/2) + 
\min(f(b), (d-c)f(b)^{1 + 1/\beta}) \lesssim \omega(\log \theta^{-1}(\sigma(R))).$$
\end{proof}

Combining the results of the previous claims, we arrive at the following conclusion.

\begin{Claim}
If for $t$ sufficiently large $\varphi(t) \gtrsim \omega(\log \theta^{-1}(t))$, where $\theta$ is as in the previous claim, then $h \in \BMOphi(Q_0)$.  In particular, for $\theta(t) = t^p$, $0< p < 1$, the condition becomes $\varphi(t) \gtrsim \omega(\frac 1 p \log t)$.  
\end{Claim}

We can now recover the result of Korenovskii that $h \in \BMO(Q_0)$ when $\omega$ is the identity and $\beta = 1$ by applying the previous claim with $\theta(t) = t^p$, $0< p < 1$, to any $\varphi$ satisfying $\varphi(t) \gtrsim \log t$. Recall that this is the same condition that gives $\BMOphi(\R^2) = \BMO(\R^2)$ in 
Corollary~\ref{cor.MlogMHL}. 

By taking $\omega$ of sublinear growth, we obtain examples of functions in $\BMOphi(Q_0)\setminus\BMOs(Q_0)$ for the corresponding choices of $\varphi$.  We will now show that for such $\varphi$, $\BMO \supsetneq \BMOphi$.

\begin{Claim}
If $\omega$ is the identity and $\beta = 1$, we have $h \in \BMO(Q_0)\setminus\BMOphi(Q_0)$ for $\varphi$ such that 
\begin{equation}
\label{eqn-alphabeta}
\limsup_{t \to \infty}\frac{\log t}{\varphi(t)} = \infty.
\end{equation}
\end{Claim} 

\begin{proof}
Since we already observed that $h \in \BMO(Q_0)$ for these choices of $\omega$ and $\beta$, we just need to show $h \not\in\BMOphi(Q_0)$.
 To do this, we will introduce rectangles of the form $R = [0,b] \times [c,2c] \subset Q_0$ for which $\varphi(\sigma(R))^{-1}\cO(h, R) \to \infty$ as $\sigma(R) \to \infty$. We take the vertex $(b,c)$ on the curve $\gamma$, meaning $c = \Phi(b)$ and therefore $R$ (with the exception of the point $(b,c)$) lies in $\cA$, and $\ell_1(R) = b = e^{-c^{-1}}$. We will assume $c$ is sufficiently small so that $\ell_2(R) = c \ge e^{-c^{-1}}$, giving us that $\sigma(R) = \ell_2(R)/\ell_1(R) = ce^{c^{-1}}$. 

Again, as in the proof of Claim 4, we use the fact that the median value minimizes the oscillation, and the fact that $h = g$ on $R$, to write 
\begin{align*}
\cO(h, R) = \cO(g,[c,2c]) & \ge \frac{1}{c} \int_c^{2c} |y^{-1} - (3c/2)^{-1}|dy \\
&= \frac{1}{c} \left[\int_c^{3c/2} (y^{-1} - (3c/2)^{-1}) dy + \int_{3c/2}^{2c} ((3c/2)^{-1} - y^{-1}) dy\right]\\
& = \frac{1}{c}\left[\log(3/2) - \log(4/3)\right] = \frac{\log 9/8}{c}.
\end{align*}
This gives
$$\varphi(\sigma(R))^{-1}\cO(h, R) 
= \frac{\log 9/8}{\varphi(ce^{c^{-1}})c} = \frac{\log c + c^{-1}}{\varphi(ce^{c^{-1}})} 
\frac{\log 9/8}{c\log c + 1}
= \frac{\log t}{\varphi(t)} 
\frac{\log 9/8}{c\log c + 1}, \quad t = ce^{c^{-1}}.$$
Note that as $c \to 0$,  the second factor on the right-hand-side converges to $\log 9/8 > 0$. For the first factor, we use \eqref{eqn-alphabeta} to get a sequence $t_n \to \infty$ for which $\frac{\log t_n}{\varphi(t_n)} \to \infty$.
Since the function $s \ra se^{s^{-1}}$ is strictly decreasing for $s < 1$ and tends to $\infty$ as $s \ra 0^+$, we can find corresponding $c_n$ tending to $0$ with $t_n = c_ne^{c_n^{-1}}$.
Taking the rectangles $R_n$ corresponding to the choice of $c_n$, we get that $\varphi(\sigma(R_n))^{-1}\cO(h, R_n) \to \infty$, showing that $h \not\in \BMOphi$.
\end{proof}

We are now ready to give a proof of Theorem~\ref{thm.main-2}.
\begin{proof}[Proof of Theorem~\ref{thm.main-2}]
If $\frac{\log t}{\varphi(t)}$ is bounded then $\BMOphi(\R^2) = \BMO(\R^2)$ by 
Corollary~\ref{cor.MlogMHL}. 

Conversely, if $\frac{\log t}{\varphi(t)}$ is not bounded then Claim 8 in the example above gives a function $h \in \BMO(Q_0)\setminus\BMOphi(Q_0)$. To see that this example extends to the corresponding BMO spaces on $\R^2$, we can use the fact that $Q_0$ is a BMO extension domain (see \cite{JONES}) and therefore the function $h \in \BMO(Q_0)$ will have an extension to a function $\BMO(\R^2)$ with comparable norm.  Since we have shown that $h$ does not have $\varphi$-moderated bounded mean oscillation on rectangles in $Q_0$, this allows us to conclude, a fortiori, that its extension is not in $\BMOphi(\R^2)$.

We know that any of choices of $\omega$ and $\beta$ in the example above will give functions $h \not\in \BMOs(Q_0)$.  Thus to conclude the proof of the theorem we just need to make sure that we choose $\varphi$ so that we can also have $h \in \BMOphi(Q_0)$ and $\BMO(Q_0) \ne \BMOphi(Q_0)$.  Taking $\omega = 1 + \log t$ gives $f \in BMO[0,1]$ in the example above (as pointed out we even have that $f$ has vanishing mean oscillation) and taking $\varphi(t) = \omega(\frac 1 p \log t)$ guarantees that $h \in \BMOphi(Q_0)$ by Claim 7.  Moreover, $\frac{\log t}{\varphi(t)} \approx \frac{\log t}{\log \log(t)} \to \infty$
as $t \to \infty$, so Claim 8 applies to show that $\BMO(Q_0) \ne \BMOphi(Q_0)$.  
\end{proof}

\end{example}

\section{(Un)boundedness of moderated maximal operators in moderated strong $\BMO$ spaces}
\label{sec:unboundedness}

We start by restating and proving Theorem~\ref{thm.MlogBMO}.

\begin{theorem}
Consider a function $f \in \BMO(\R^2)$ and a moderating function $\varphi$ satisfying $\varphi(t) \gtrsim 1 + \log t$.   If $\Mphi f$ is not identically infinite then
$$\|\Mphi f\|_\BLO \le C\|f\|_\BMO.$$
\end{theorem}

\begin{proof}
As in the proof of Corollary~\ref{cor.MlogMHL}, we may assume without loss of generality that $f \ge 0$.  Following the idea of \cite[Lemma 1]{Bennett}, it suffices to show the pointwise inequality
$$(\Mphi f)_Q \le C\|f\|_\BMO + \inf_Q \Mphi f$$
for an arbitrary square $Q$. To do this, we
combine the pointwise inequality in Corollary~\ref{cor.MlogMHL} with the original result of \cite[Lemma 1]{Bennett} for the Hardy-Littlewood maximal function to obtain
$$(\Mphi f)_Q \le (\MHL f)_Q + C\|f\|_\BMO \le C'\|f\|_\BMO + \inf_Q \MHL f.$$
We conclude by applying the pointwise inequality $\MHL f \le \Mphi f$ from Lemma~\ref{lem-Mphi} to deduce that $\inf_Q \MHL f \le \inf_Q \Mphi f$.
\end{proof}

Assume that $\alpha,\beta>0$ satisfy $\alpha+\beta\leq 1$ and define, for $(x,y)\in\R^2\setminus\{(0,0)\}$:
$$
f(x,y):=\log_-^\alpha |x|\cdot \log_-^\beta |y|,
$$
where $\log_-t:=\max\{0,-\log t\}$ for $t>0$. It is proven by Shaabani in \cite[Corollary~4.4]{SHAABANI} that $f\in BMO(\R^2)$. For $\alpha=\beta=\frac 12$, we now show that $f$ belongs to a range of moderated strong $\BMO$ spaces.
 
 \begin{Lemma}\label{lem.rac-bmo}
 Assume that $\varphi:[1,\infty)\to [1,\infty)$ is nondecreasing and satisfies, for $t\geq 1$:
 $$
 \varphi(t)\gtrsim 1+\sqrt{\log t}
 $$
 Under this assumption, the function
 $f\in \BMO(\R^2)$ defined for $(x,y)\neq (0,0)$ by:
 $$
 f(x,y):=\sqrt{\log_- |x|\log_- |y|},
 $$
 belongs to $\BMO_\varphi(\R^2)$.
 \end{Lemma}
 \begin{proof}
 Fix a rectangle $R=I\times J\in\calR$. According to \cite[Lemma~4.1 \emph{sq.}]{SHAABANI}, one has:
$$
\frac{1}{\varphi[\sigma(R)]}\cO(f,R)
\leq 
\frac{1}{\varphi[\sigma(R)]}
\left[\cO\left(\log_-^{\frac 12},J\right)\strokedint_I \log_-^{\frac 12}(t)\,dt+\cO\left(\log_-^{\frac 12},I\right)\strokedint_J \log_-^{\frac 12}(t)\,dt\right]
$$
According to the latter inequality, due to the symmetric nature of its right-hand side (it remains the same if $I$ and $J$ are exchanged), in order to show $f \in \BMO_\varphi(\R^2)$, it suffices to prove that one has:
$$
\sup_{0<\eta\leq \delta}
\cO_{\varphi,\delta,\eta}(f) <\infty,
$$
where one defines, for $0<\eta\leq\delta$:
$$
\cO_{\varphi,\delta,\eta}(f):=
\frac{1}{\varphi\left(\frac{\delta}{\eta}\right)}
\left[\sup_{|J|=\eta}
\cO\left(\log_-^{\frac 12},J\right)\sup_{|I|=\delta}\strokedint_I \log_-^{\frac 12}(t)\,dt+\sup_{|I|=\delta}\cO\left(\log_-^{\frac 12},I\right)\sup_{|J|=\eta}\strokedint_J \log_-^{\frac 12}(t)\,dt\right].
$$
Yet it follows from \cite[proof of Corollary~4.4]{SHAABANI} that one has, for $0<\gamma<\frac 12$:
\begin{equation}\label{eq.estimees-Shahab-1}
\sup_{|I|=\gamma} \strokedint_I \log_-^{\frac 12 }(t)\,dt\simeq(-\log\gamma)^{\frac 12 }
\qquad\text{and}\qquad
\sup_{|J|=\gamma}\cO\left(\log_-^{\frac 12}, J\right)\simeq (-\log\gamma)^{-\frac 12 }.
\end{equation}
Hence, for $0<\eta\leq\delta\leq\frac 12$, letting $a = \log \frac{1}{\eta}$ and $b = \log \frac{1}{\delta}$, we can estimate as follows:
\begin{multline*}
\cO_{\varphi,\delta,\eta}(f)\lesssim
\frac{1}{1+\sqrt{\log\frac{\delta}{\eta}}}\left(\sqrt{\frac{\log \frac{1}{\delta}}{\log \frac{1}{\eta}}}+\sqrt{\frac{\log \frac{1}{\eta}}{\log \frac{1}{\delta}}}\right)
\\
\le
\frac{1+\sqrt{\frac{a}{b}}}{1+\sqrt{a - b}} = \frac{\sqrt{b}+\sqrt{a}}{\sqrt{b}(1+\sqrt{a - b})} \le \frac{2\sqrt{b}+\sqrt{a-b}}{\sqrt{b}(1+\sqrt{a - b})} \le \frac{2\sqrt{b}}{\sqrt{b}} = 2,
\end{multline*}
where we've use the fact that $2\sqrt{b} \ge 2\sqrt{\log 2} = \sqrt{\log 16}>1$.

In order to deal with the case $0<\eta<\frac 12 \leq \delta$, observe that we can write, for $\gamma\geq \frac 12$, using again \cite[proof of Corollary~4.4]{SHAABANI}:
\begin{equation}\label{eq.estimees-Shahab-2}
\sup_{|I|=\gamma} \strokedint_I \log_-^{\frac 12 }(t)\,dt\simeq \frac{1}{\gamma}
\qquad\text{and}\qquad
\sup_{|J|=\gamma}\cO\left(\log_-^{\frac 12}, J\right)\simeq \frac{1}{\gamma}.
\end{equation}
For $0<\eta<\frac 12\leq \delta$, we hence compute, using \eqref{eq.estimees-Shahab-1} and \eqref{eq.estimees-Shahab-2} and the fact that one has $\frac{1}{\eta}>2$ and $\delta\geq \frac 12$:
\begin{multline*}
\cO_{\varphi,\delta,\eta}(f)
\lesssim
\frac{1}{\varphi\left(\frac{\delta}{\eta}\right)}\left(\frac{1}{\delta\sqrt{\log\frac{1}{\eta}}}+\frac{1}{\delta}\sqrt{\log\frac{1}{\eta}}\right)\lesssim\frac{1}{1+\sqrt{\log\frac{\delta}{\eta}}}\left(\frac{2}{\sqrt{\log 2}}+\frac{1}{\delta}\sqrt{\log\frac{1}{\eta}}\right)\\
\leq 
\frac{2}{\sqrt{\log 2}}+\frac{1}{\delta}\cdot \frac{\sqrt{\log\frac{1}{\eta}}}{1+\sqrt{\log\frac{\delta}{\eta}}}
\leq 
\frac{2}{\sqrt{\log 2}}+\frac{1}{\delta}\cdot \frac{\sqrt{\log\frac{1}{\eta}}}{1+\sqrt{\log\frac{1}{2\eta}}}\leq \frac{2}{\sqrt{\log 2}}+2\sqrt{\log 2}\ ;
\end{multline*}
to prove the latter inequality, we used the fact that the function $t\mapsto \frac{\sqrt{\log t}}{1+\sqrt{\log\frac{t}{2}}}$ on $[2,\infty)$ is bounded from above by its value at $2$, $\sqrt{\log 2}$.

If finally, one has $\frac 12\leq \eta\leq\delta$, there holds, according to \eqref{eq.estimees-Shahab-2}:
$$
\cO_{\varphi,\delta,\eta}(f)\lesssim
\frac{1}{\varphi\left(\frac{\delta}{\eta}\right)}\left(\frac{1}{\delta}\cdot\frac{1}{\eta}+\frac{1}{\eta}\cdot\frac{1}{\delta}\right)\leq 8.
$$

In summary, we have proved that one has: $$
\sup_{0<\eta\leq \delta}\cO_{\varphi,\delta,\eta}(f) <\infty,
$$
which ensures, as was discussed above, that one has $f\in BMO_\varphi(\R^2)$. The proof is complete.
\end{proof}
 \begin{Remark}
 Observe that the function $f$ in the preceding lemma does \emph{not} belong to $\BMOs(\R^2)$. 
 \end{Remark}
 
 Given a function $f$ defined on $\R^2$ and $h\in\R^2$ a vector, we define the translated function $\tau_h f:\R^2\to\R$ by letting, for $x\in\R^2$, $\tau_h f(x):=f(x-h)$. As is the case for $\BMO$ (see \cite[Lemma~4.7]{SHAABANI}), superposing appropriate translated copies of a function in $\BMO_\varphi$ can yield a function in $\BMO_\varphi$~---~the proof being substantially more delicate in this moderated version.
 \begin{Lemma}\label{lem.translates}
 Assume that $\varphi$ is a sublinear, concave moderating function.
 Assume also that $(x_k)\subseteq\R^2$ is a (finite or infinite) sequence with $\|x_k-x_l\|\geq 3\sqrt{2}$ for any $k\neq l$.
For any $f\in \BMO_\varphi(\R^2)$ with $f=0$ outside $Q_0:=[-1,1]^2$, one then has $g:=\sum_{k} \tau_{x_k}f\in \BMO_{\varphi}(\R^2)$ and $\|g\|_{\BMO_{\varphi}}\lesssim \|f\|_{\BMO_\varphi}$.
 \end{Lemma}
 
 \begin{proof}
  Denote $\tau_{x_k}f$ by $f_k$ and note that the support of  $f_k$ lies in the square $Q_k:= x_k + Q_0$.  Denote its dilate $\frac 32 Q_k = x_k + \frac 32Q_0$ by $Q_k^*$. Note that the assumption on the Euclidean distance between the centers of these squares implies $\|x_k-x_l\|_\infty \ge \|x_k-x_l\|/\sqrt{2}\ge 3$ for $k\neq l$, meaning the distance between $Q_k$ and $Q_l$ is at least $1$ in either the horizontal or the vertical direction, and 
  $Q_k^*$ and $Q_l^*$
  have disjoint interiors.
  
 Fix a rectangle $R\in\calR$ and set $R_k:= Q_k\cap R$ for each $k$. If $L(R)\leq 1$, then there is at most \emph{one} $k$, which we by $k_0$ (if it exists), for which $|R_{k_0}| > 0$, and for all other $k$, $f_k$ vanishes almost everywhere on $R$. Thus we have:
 $$
 \frac{1}{\varphi[\sigma(R)]}\cO(g,R)= \frac{1}{\varphi[\sigma(R)]}\cO( f_{k_0},R)= \frac{1}{\varphi[\sigma(R-x_{k_0})]} \cO(f,R-x_{k_0})\leq \|f\|_{\BMO_\varphi}.
 $$
 
 If one has $L(R)>1$, observe that there holds:
 \begin{equation}\label{eq.ineg-osc-somme-1}
 \cO(g,R)\leq 2\strokedint_R |g|
 \leq \frac{2}{|R|} 
 \sum \int_{R_k} |f_k|.
\end{equation}
\paragraph{First case: $L(R) \ge \ell(R) > 1$.} In this case, for any $x \in R$, there is a square $Q^x$ of  sidelength $\frac 1 2$ with sides parallel to the axes such that $x \in Q^x \subset R$.  If $x \in R_k = Q_k\cap R$, we have that $Q^x \subset Q_k^* \cap R$ and therefore
$|Q_k^* \cap R| \ge \frac 1 4$.  This gives
$$\#\{k : R_k\neq\emptyset\} \le 4\sum_{k: R_k\neq\emptyset} |Q_k^* \cap R|  \le 4|R|,$$
where we have used the pairwise disjointness of the interiors of the cubes $Q_k^*$.
Combining this with \eqref{eq.ineg-osc-somme-1}, we get:
$$
 \cO(g,R)\leq \frac{2\#\{k : R_k\neq\emptyset\}}{|R|}\|f_k\|_1\le 
8\|f\|_1.$$
Finally, from the assumption that $f=0$ outside $Q_0$ (note this means we are not considering $f$ modulo constants), we get, as in \cite[proof of Lemma 4.7]{SHAABANI}, $\|f\|_1\lesssim \|f\|_{\BMO}$, and we know this is bounded by $\|f\|_{\BMO_\varphi}$.

\paragraph{Second case: $L(R) > 1 \ge \ell(R)$.}
For $k$ for which $R_k\neq\emptyset$, we must have that $R$ extends past $Q_k$ in one of the directions parallel to its longer side.  Doubling $R_k$ in that direction, into the complement of $Q_k$, we obtain a rectangle
$\tilde{R}_k$ 
 containing $R_k$ and satisfying:
 $$\left|\tilde{R}_k\right| = 2|R_k|,\quad \sigma\left(\tilde{R}_k\right)\leq 2 \sigma(R_k), \quad \text{and }\left|\tilde{R_k}\setminus Q_k\right|= \frac 12 \left|\tilde{R}_k\right|.$$
 Recalling that one has $f_k=0$ on $\tilde{R}_k\setminus Q_k$ and  estimating the oscillation on $\tilde{R}_k$ by a double average (see \cite[Proposition~4.1]{Shapes}) we have:
 \begin{multline*}
 \cO\left(f_k,\tilde{R}_k\right)
 \geq \frac 12 \strokedint_{\tilde{R}_k} \strokedint_{\tilde{R}_k} |f_k(x)-f_k(y)|\,dx\,dy\geq \\\frac 12 
 \frac{1}{\left|\tilde{R}_k\right|^2}
 \int_{\tilde{R}_k\setminus Q_k} \int_{R_k}|f_k(x)|\,dx\,dy
 = \frac{1}{8} \strokedint_{{R}_k}  |f_k|.
 \end{multline*}
 There hence holds, using the above inequality and inequality \eqref{eq.concave-sub} in Remark~\ref{rmk.sublinear} (here for $t=2$):
 $$
 \int_{R_k} |f_k|\le 8|R_k| \varphi[\sigma(\tilde{R}_k)]\frac{
 \cO\left(f_k,\tilde{R}_k\right)}{\varphi[\sigma(\tilde{R}_k)]} \le 8|R_k| \varphi[2\sigma(R_k)] \|f\|_{\BMO_\varphi}\lesssim |R_k|\varphi[\sigma(R_k)] \|f\|_{\BMO_\varphi}.
 $$
 Combining \eqref{eq.ineg-osc-somme-1} with the previous estimate, we get:
 \begin{equation}
 \label{eq.ineq-osc-sum}
 \cO(g,R)
\lesssim \frac{\|f\|_{\BMO_\varphi}}{|R|}\sum |R_k|\varphi[\sigma(R_k)].
 \end{equation}
 Set $\alpha:=\sum |R_k|$  and observe that, since $\varphi$ is concave, one has:
\begin{equation}
 \label{eq.concavity}
 \sum |R_k|\varphi[\sigma(R_k)]=
 \alpha \sum\frac{|R_k|}{\alpha}\varphi[\sigma(R_k)]\leq
 \alpha \varphi\left(\frac{1}{\alpha}\sum |R_k|\sigma(R_k)\right).
 \end{equation}
For each $k$ with $R_k = Q_k \cap R \neq \emptyset$, since $L(R_k) \le L(Q_k)$, we can enlarge $R_k$ to a square of area $|R_k|\sigma(R_k) = L(R_k)^2$ contained in $Q_k$.  Furthermore, since $Q_k \subset R + 2Q_0$ and the $Q_k$ are pairwise disjoint, we can write:
 $$\sum |R_k|\sigma(R_k)
\le \sum_{k: Q_k \cap R \neq \emptyset} |Q_k| \le 
|R + 2Q_0| = (L(R) + 4) (\ell(R) + 4)\le 25 L(R)^2 = 25 |R|\sigma(R).
$$
Combining this with \eqref{eq.ineq-osc-sum} and \eqref{eq.concavity}, we have:
 $$
 \frac{1}{\varphi[\sigma(R)]}\cO(g,R)\lesssim \|f\|_{\BMO_\varphi}\cdot \frac{1}{ \frac{|R|}{\alpha}\varphi[\sigma(R)]}\cdot \varphi\left(\frac{25|R|}{\alpha}\cdot\sigma(R)\right)\le 25 \|f\|_{\BMO_\varphi},
 $$
 where we again used inequality \eqref{eq.concave-sub} in Remark~\ref{rmk.sublinear}, this time with $t = \frac{25|R|}{\alpha}$. Taking the supremum over all $R \in \calR$ concludes the proof.
 \end{proof}

The next theorem, which rephrases Theorem~\ref{thm.main-4}, deals with the unboundedness of some moderated strong maximal operators from some moderated strong $\BMO$ spaces to the classical square $\BMO$. 
\begin{Theorem}
Assume that $\varphi$ and $\psi$ are moderating functions satisfying the following conditions:
\begin{itemize}
    \item[(i)] $\varphi$ is concave, sublinear and satisfies, for $t\geq 1$:
    $$
    \varphi(t)\gtrsim 1+\sqrt{\log t}\ ;
    $$
    \item[(ii)] $\psi(t)=o\left(\sqrt{\log \log t}\right)$ for $t\to\infty$.
\end{itemize}
Under those assumptions, $M_\varphi$ is \emph{not} bounded from $BMO_\varphi$ to $BMO$.
\end{Theorem}
\begin{proof}
    We here follow closely the proof of \cite[Theorem~4.6]{SHAABANI}. Defining $f(x,y):=\sqrt{\log_-|x|\log_-|y|}$ for $(x,y)\in\R^2\setminus\{(0,0)\}$ as in Lemma~\ref{lem.rac-bmo}, we get $f\in\BMO_\varphi(\R^2)$. As in the proof of \cite[Theorem~4.6]{SHAABANI}, define for $N\in\N^*$ a function $g_N$ by:
    $$
    g_N:=\sum_{k=0}^N \sum_{m=2^k}^{2^{k+1}-1} \tau_{(3\sqrt{2}m,\frac kN )}f
    $$
    in such a way that one has $\|g_N\|_{\BMO_{\varphi}}\lesssim 1$ using Lemma~\ref{lem.translates} and assumption (i).

    Fixing $(x,y)\in [0,1]^2$ and $N\geq 2$ and choosing $l<N$ with $\frac lN \leq y<\frac{l+1}{N}$ we compute, using the rectangle $R:=I\times J$ with $I:=[0,3\cdot 2^{l+1}\sqrt{2}]$ and $J:=[\frac lN , \frac{l+1}{N}]$ (the eccentricity of which is $3\sqrt{2}N2^{l+1}\leq 3\sqrt{2}N2^{N+1}$) and the estimates in \cite[proof of Theorem~4.6]{SHAABANI}:
    $$
    M_\psi g_N(x,y)\gtrsim \frac{\sqrt{\log N}}{\psi[3\sqrt{2}N2^{N+1}]}.
    $$
    There hence holds, as in the proof of \cite[Theorem~4.6]{SHAABANI}:
    $$
    \cO(M_\psi g_N, [-3,3]^2)\gtrsim \frac{\sqrt{\log N}}{\psi[3\sqrt{2}N2^{N+1}]}.
    $$
    By assumption (ii), the right-hand side of the latter equation tends to $+\infty$ as $N\to +\infty$, which ensures $\|M_\psi g_N\|_{\BMO}\to +\infty$, $N\to +\infty$.
\end{proof}

\textbf{Acknowledgements.} Part of the work in this article was done during the authors' visits to the CRM and CIRM as part of the CRM-CIRM collaboration agreement. It was also partially supported by the Université Paris-Saclay, the FRQ-CRM-CNRS exchange program and the NSERC Discovery Grant held by the first author at Concordia University. The second author is immensely grateful to Professor Joseph M. Rosenblatt for having introduced him to the study of Zygmund-type maximal operators and ``corrected'' maximal operators \cite{JR}.

\textbf{Declaration on AI tools.} The authors hereby mention that the current work has been prepared without the use of any generative AI tools.

\bibliographystyle{plain}
\bibliography{DM}

\vspace{0.3cm}
\noindent
\small{\textsc{Galia Dafni}}\\[0.1cm]
\small{\textsc{Department of Mathematics \& Statistics},}
\small{\textsc{Concordia University},}
\small{\textsc{1455 De Maisonneuve Blvd. W.,
Montreal, QC  H3G 1M8,}}
\small{\textsc{Canada}}\\
\footnotesize{\texttt{galia.dafni@concordia.ca}.}

\vspace{0.3cm}
\noindent
\small{\textsc{Laurent Moonens}}\\[0.1cm]
\small{\textsc{Laboratoire de Math\'ematiques d'Orsay, Universit\'e Paris-Saclay, CNRS UMR 8628},}
\small{\textsc{B\^atiment 307},}
\small{\textsc{F-91405 Orsay Cedex},}
\small{\textsc{Fran\-ce}}\\
\footnotesize{\texttt{laurent.moonens@universite-paris-saclay.fr}.}

\end{document}